\documentclass[11pt]{article}
\usepackage{cite}
\usepackage{mathrsfs}
\usepackage{amsfonts}
\usepackage{amsmath}
\usepackage{amsfonts,amssymb,color}
\usepackage{dsfont}
\usepackage{curves}
\usepackage{mathrsfs}
\usepackage{pifont}
\usepackage{enumitem}
\usepackage{amssymb}
\usepackage{latexsym,amsmath,amssymb,amsfonts,epsfig,graphicx,cite,psfrag}
\usepackage{eepic,color,colordvi,amscd}
\usepackage{tikz}
\usetikzlibrary{shapes.geometric, arrows.meta, positioning, fit}
\usetikzlibrary{shapes, arrows.meta, positioning, calc}

\newtheorem{theorem}{Theorem}[section]
\newtheorem{proposition}{Proposition}[section]

\newtheorem{lemma}{Lemma}[section]
\newtheorem{corollary}{Corollary}[section]

\newtheorem{claim}{Claim}[section]

\newcommand{\qed}{\hfill\rule{0.5em}{0.809em}}

\def\emptyset{\mbox{{\rm \O}}}

\def\qed{\hfill \ensuremath{\square}}

\def\pf{\noindent {\it Proof. }}

\usepackage[colorlinks=true,linkcolor=blue,citecolor=blue,urlcolor=blue]{hyperref}

\begin{document}
	\title{Four vertices with $k$ openly disjoint cycles in digraphs}
\author{Junran Yu$^{1}$\footnote{Email: nnuyu@foxmail.com}, \; Hong-Jian Lai$^{2,3}$\footnote{Email: hjlai2015@hotmail.com},  \; Xiaoyan Zhang$^{1}$\footnote{Corresponding author: zhangxiaoyan@njnu.edu.cn}\\
	\small $^1$Institute of Mathematics, School of Mathematical Sciences\\
	\small Nanjing Normal University, 1 Wenyuan Road,  Nanjing, 210023,  China\\
	\small $^2$ Department of Mathematics, West Virginia University, Morgantown, 26506, USA\\
	\small $^3$ School of Mathematics and Systems Science\\
	\small Guangdong Polytechnic Normal University, Guangzhou, 510665, China
}
\date{}
\maketitle

\begin{abstract}
Let $D$ be a finite simple strongly $(k-1)$-connected digraph with minimum semidegree $\delta(D)$ at least $k\ge 3$. Mader proved that at least two vertices of $D$ each lie on $k$ directed cycles that pairwise only these two vertices in common (J. Graph Theory. 63 (2010), 93–105) and conjectured that at least four vertices of $D$ have this property. The bound of four is best possible, as shown by examples of Mader. In this paper, we confirm this conjecture.
\end{abstract}

\section{Introduction}\label{sec:introduction}
Throughout this paper, digraphs are finite and have neither loops
nor parallel arcs. Opposite arcs $uv$ and $vu$ are allowed. For a digraph $D$, let $\delta^+(D)$ and $\delta^-(D)$ denote its minimum outdegree and minimum indegree, respectively, and define
$\delta(D)=\min\{\delta^+(D),\delta^-(D)\}$ for its minimum semidegree.
Let $\kappa(D)$ denote the strong vertex-connectivity of $D$.
Directed cycles $C_1,\ldots,C_t$ through a vertex $x$ are
\emph{openly disjoint} if
$V(C_i)\cap V(C_j)=\{x\}$ whenever $i\neq j$.
Let $c_D(x)$ be the maximum number of openly disjoint directed cycles through $x$, and let
$c(D)=\max\limits_{x\in V(D)}c_D(x)$.

Degree conditions for the existence of disjoint directed cycles
have long been studied in both structural and extremal graph theory. A classical example is the
Bermond--Thomassen conjecture~\cite{BermondThomassen1981}, which asserts that for every integer $t\ge1$, every digraph $D$ with
$\delta^+(D)\ge2t-1$ contains $t$ pairwise vertex-disjoint
directed cycles.  
A related problem concerns directed cycles through a common
vertex that are otherwise vertex-disjoint.
In this paper, we study the number of vertices $x$ satisfying
$c_D(x)\ge k$ under assumptions on the minimum semidegree
and strong vertex-connectivity of $D$.

One motivation for studying $c(D)$ comes from conjectures relating
the order, degree and girth of a digraph.
 Let $g(D)$ be the girth of $D$, that is, the length of a shortest directed cycle. For a positive integer $r$, the Behzad--Chartrand--Wall conjecture~\cite{BehzadChartrandWall1970} asserts that every $r$-regular digraph $D$ satisfies
 $|V(D)|\geq r(g(D)-1)+1$, where $r$-regular means that every vertex of $D$ has indegree and outdegree $r$.
The Caccetta--H\"aggkvist conjecture~\cite{CaccettaHaggkvist1978} asserts the same bound under the more general assumption $\delta^+(D)\geq r$. If $D$ contains $t$ openly disjoint directed cycles through a vertex, then their union has at least $1+t(g(D)-1)$ vertices, and consequently
$|V(D)|\geq 1+t(g(D)-1)$. Hence the inequality $c(D)\ge r$ would imply the desired girth bound.
Ho\`ang and Reed~\cite{HoangReed1987} proposed a strengthening of
the Caccetta--H\"aggkvist conjecture.
They conjectured that every digraph with $\delta^+(D)\ge r$
contains directed cycles $C_1,\ldots,C_r$ such that
$\left|V(C_i)\cap\bigcup_{j<i}V(C_j)\right|\le1$
for $2\le i\le r$.
This intersection condition also yields the girth bound by counting
vertices, and it is satisfied by any family of openly disjoint
directed cycles through a common vertex.

The existence of openly disjoint cycles is already nontrivial for
small degree conditions.
Thomassen~\cite{Thomassen1985Linkage} proved that every digraph $D$
with $\delta^+(D)\ge2$ satisfies $c(D)\ge2$.
He also constructed for every positive integer $r$, a digraph $D$
with $\delta(D)\ge r$ and $c(D)\le2$~\cite{Thomassen1985Even}.
Hence arbitrarily large minimum indegree and outdegree can not even force $c(D)\ge3$.
Strong vertex-connectivity provides an additional condition.
By Menger's theorem, $c_D(x)\ge\kappa(D)$ for every vertex $x$.
In particular, every vertex of a strongly $k$-connected digraph
lies on $k$ openly disjoint directed cycles.
When $\delta(D)\ge k$, it is natural to ask how much connectivity
is needed to guarantee $c_D(x)\ge k$ for some vertex $x$,
and how many vertices must satisfy this inequality.
Mader proved the following result.

\begin{theorem}{\cite{Mader2010JGT}}\label{thm:mader}
	Let $k$ be a positive integer and let $D$ be a digraph with
	$\delta(D)\geq k$ and $\kappa(D)\geq k-2$.
	Then $c(D)\geq k$.
\end{theorem}

For every $k\ge3$, the condition $\kappa(D)\geq k-2$ in
Theorem~\ref{thm:mader} cannot be relaxed to
$\kappa(D)\ge k-3$, as shown by Mader's
examples~\cite[Example~4.5]{Mader2010JGT}.
Under the stronger assumption $\kappa(D)\ge k-1$,
his argument gives at least two vertices $x$ with $c_D(x)\ge k$.

\begin{theorem}{\cite{Mader2010JGT}}\label{thm:two-vertices}
	Let $k\geq3$ be an integer and let $D$ be a digraph with
	$\delta(D)\geq k$ and $\kappa(D)\geq k-1$.
	Then
	$\bigl|\{x\in V(D):c_D(x)\ge k\}\bigr|\geq2$.
\end{theorem}

Mader conjectured that this lower bound can be improved to
four~\cite[Conjecture~4.4]{Mader2010JGT}
(see also~\cite[Conjecture~1.4]{Mader2010DM}).
Our main result confirms this conjecture.

\begin{theorem}\label{thm:four-vertices}
	Let $k\geq3$ be an integer and let $D$ be a digraph with
	$\delta(D)\geq k$ and $\kappa(D)\geq k-1$.
	Then $\bigl|\{x\in V(D):c_D(x)\ge k\}\bigr|\geq4$.
\end{theorem}

The bound of four is best possible.
Indeed, for every $k\ge3$,
Mader~\cite[Example~4.3]{Mader2010JGT} constructed digraphs of
arbitrarily large order with $\delta(D)=k$ and $\kappa(D)=k-1$
in which exactly four vertices $x$ satisfy $c_D(x)\ge k$.
Mader also conjectured that every digraph $D$ with
$\delta(D)\ge k$ and $\kappa(D)=k-2$ should contain at least two,
and perhaps even four vertices $x$ with
$c_D(x)\ge k$~\cite{Mader2010JGT}.
The following result shows that the four-vertex conclusion fails
under $\kappa(D)=k-2$.

\begin{proposition}\label{prop:two-vertices-example}
	For every integer $k\ge5$, there exists a digraph $D$ of order
	$4k-2$ with $\delta(D)=k$ and $\kappa(D)=k-2$ such that
	$\bigl|\{x\in V(D):c_D(x)\ge k\}\bigr|=2$.
\end{proposition}

Hence the connectivity assumption $\kappa(D)\geq k-1$ in
Theorem~\ref{thm:four-vertices} cannot be relaxed
to $\kappa(D)\ge k-2$ in general. Mader~\cite{Mader2010JGT} also studied openly disjoint cycles in regular digraphs. For a positive integer $r$, let
$c_r=\min\{c(D):D\text{ is an }r\text{-regular digraph}\}$.
Seymour asked whether $c_r=r$ for every positive integer $r$.
Mader~\cite{Mader2010JGT} proved $c_3=3$ and gave a negative answer for every $r\ge8$. He later showed that $c_r\ge4$ for
$r\ge7$~\cite{Mader2010DM}. Steiner~\cite{Steiner2026} confirmed Mader's conjecture that $c_r\to\infty$ as $r\to\infty$ by proving the linear lower bound $c_r\ge\lceil3r/22\rceil$.
Very recently, Chen, Wu and Chen~\cite{ChenWuChen2026} established
$\left\lceil\frac r6\right\rceil\leq c_r\leq5\left\lceil\frac r6\right\rceil$ and constructed counterexamples to the question of Seymour for $r=6,7$. The cases $r=4,5$ remain open.
For finite vertex-transitive digraphs, Seymour's question has
an affirmative answer.
Mader~\cite{Mader2010JGT} proved that every such digraph $D$
of degree $r$ satisfies $c_D(x)=r$ for every $x\in V(D)$.
Hamidoune~\cite{Hamidoune2010} later gave another proof
of this result using an isoperimetric method.
 
The remainder of the paper is organized as follows.
Section~\ref{sec:preliminaries} gives the terminology and
preliminary results on directed separations, fragments and atoms.
Section~\ref{sec:proof} proves Theorem~\ref{thm:four-vertices}.
Section~\ref{sec:two-vertices-example} gives the construction
in Proposition~\ref{prop:two-vertices-example}.

\section{Preliminaries}\label{sec:preliminaries}
For simplicity, we let $V(D)=V$. For $X\subseteq V$, let $D[X]$ denote the subdigraph of $D$ induced by $X$ and let $D-X=D[V\setminus X]$.
For a vertex $x\in V$, the \emph{out-neighborhood} and \emph{in-neighborhood} of $x$ are $N_D^+(x)=\{y\in V\setminus\{x\}:xy\in A(D)\}$ and
$N_D^-(x)=\{y\in V\setminus\{x\}:yx\in A(D)\}$. Define
$d_D^+(x)=|N_D^+(x)|$ and $d_D^-(x)=|N_D^-(x)|$
be its \emph{outdegree} and \emph{indegree}.
For $X\subseteq V$, its out-neighborhood and in-neighborhood
are defined by
$N_D^+(X)=\left(\bigcup_{x\in X}N_D^+(x)\right)\setminus X$
and
$N_D^-(X)=\left(\bigcup_{x\in X}N_D^-(x)\right)\setminus X$.
Unless otherwise specified, the neighborhoods are taken in $D$
and we omit the subscript. For $X,Y\subseteq V$, let
$A_D(X,Y)=\{uv\in A(D):u\in X,\ v\in Y\}$. For disjoint vertex sets $X,Y$, define $X\times Y=\{xy:x\in X,\ y\in Y\}$.
The \emph{strong vertex-connectivity} $\kappa(D)$ is the minimum
cardinality of a set $S\subseteq V$ such that $D-S$ is not
strongly connected or has at most one vertex.
As usual, the complete digraph on $n$ vertices $\overleftrightarrow K_{n}$ has
connectivity $\kappa(\overleftrightarrow K_{n})=n-1$. For distinct vertices $x,y\in V(D)$, an $(x,y)$-path is a directed
path from $x$ to $y$.
A family of distinct $(x,y)$-paths $P_1,\ldots,P_t$ is
\emph{openly disjoint} if
$V(P_i)\cap V(P_j)=\{x,y\}$ for all $i\neq j$. The \emph{reverse digraph} $\overleftarrow D$ is obtained by replacing every arc $uv$ of $D$ by $vu$.

\subsection{Vertex separations and vertex fragments}
We use the vertex-fragment terminology introduced by
Mader~\cite{Mader2010JGT}.
For $x\in V$, a set $S\subseteq V\setminus\{x\}$ is
\emph{$(x,x)$-separating} if $D-S$ contains no directed cycle
through $x$.
An \emph{$(x,x)$-cut} is an $(x,x)$-separating set of minimum
cardinality.
A \emph{directed separation} of $D$ is a triple
$(F,S,\overline F)$ of pairwise disjoint possibly empty
subsets of $V$ such that
$V=F\cup S\cup\overline F$ and $A_D(F,\overline F)=\emptyset$.
In particular, $\overline F=V\setminus(F\cup S)$.
Such a separation is an \emph{$(x,x)$-separation} if
$x\notin S$ with $N^+(x)\cap\overline F=\emptyset$ and $N^-(x)\cap F=\emptyset$.
If $(F,S,\overline F)$ is an $(x,x)$-separation and
$S$ is an $(x,x)$-cut, then $F$ is called a
\emph{positive $x$-fragment to $S$}, and $\overline F$
is called its \emph{complementary negative $x$-fragment}.
A positive or negative $x$-fragment for some $x\in V$
is called a \emph{vertex fragment}.

\begin{lemma}\label{lem:root-menger}
	For every vertex $x\in V$, we have $c_D(x)=\min\{|S|:S\text{ is }(x,x)\text{-separating}\}$.
	In particular, $c_D(x)\ge\kappa(D)$.
\end{lemma}
\pf
Let $D_x$ be the digraph obtained from $D$ by splitting $x$
into a source vertex $x^+$ and a sink vertex $x^-$ which
replace each arc $xu$ by $x^+u$ and each arc $ux$ by $ux^-$,
leaving all other arcs unchanged.
Since $D$ has no loops, hence there is no arc $x^+x^-$ in $D_x$.
Directed cycles through $x$ in $D$ correspond to 
$(x^+,x^-)$-paths in $D_x$ and openly disjoint cycles
correspond to internally vertex-disjoint paths.
Moreover, for every $S\subseteq V\setminus\{x\}$,
the digraph $D_x-S$ contains a $(x^+,x^-)$-path
if and only if $D-S$ contains a directed cycle through $x$.
Thus the vertex sets separating $x^+$ from $x^-$ in $D_x$,
with both endpoints excluded, are precisely the
$(x,x)$-separating sets in $D$.
The directed vertex version of Menger's theorem therefore gives
$c_D(x)=\min\{|S|:S\text{ is }(x,x)\text{-separating}\}$.

Now suppose that an $(x,x)$-separating set $S$ satisfies
$|S|<\kappa(D)$.
Then $D-S$ is strongly connected. Moreover, since
$\kappa(D)\le |V|-1$, we have
$|V(D-S)|=|V|-|S|\ge |V|-\kappa(D)+1\ge2$.
As $x\notin S$, the digraph $D-S$ therefore contains a directed
cycle through $x$, contrary to the choice of $S$.
Hence every $(x,x)$-separating set has size at least
$\kappa(D)$, and the equality above yields
$c_D(x)\ge\kappa(D)$.
\qed

\begin{lemma}\label{lem:vertex-fragments}
	A set $S\subseteq V\setminus\{x\}$ is $(x,x)$-separating
	if and only if there exist sets $F,\overline F\subseteq V$
	such that $(F,S,\overline F)$ is an $(x,x)$-separation.
	If $(F,S,\overline F)$ is an $(x,x)$-separation and
	$S$ is an $(x,x)$-cut, then
	$N^+(F\cup\{x\})=S=N^-(\overline F\cup\{x\})$.
	Moreover, both
	$(F\setminus\{x\},S,\overline F\cup\{x\})$ and $(F\cup\{x\},S,\overline F\setminus\{x\})$
	are $(x,x)$-separations.
\end{lemma}

\pf
Suppose first that $S$ is $(x,x)$-separating. Let $F$ be the set of all vertices $v\in V\setminus(S\cup\{x\})$
such that $D-S$ contains a $(x,v)$-path and let
$\overline F=V\setminus(F\cup S)$.
Then $x\in\overline F$ and $N^+(x)\subseteq F\cup S$.
If $ux\in A(D)$ for some $u\in F$, then a 
$(x,u)$-path in $D-S$ together with the arc $ux$,
forms a directed cycle through $x$ in $D-S$,
contrary to the assumption that $S$ is $(x,x)$-separating.
If $uv\in A(D)$ for some $u\in F$ and
$v\in\overline F\setminus\{x\}$, then a
$(x,u)$-path in $D-S$ can be extended by the arc $uv$
to a  $(x,v)$-path in $D-S$, contrary to the definition of $F$.
Hence $A_D(F,\overline F)=\emptyset$ and
$N^-(x)\cap F=\emptyset$. Together with $x\notin S$ and $N^+(x)\cap\overline F=\emptyset$, these show that $(F,S,\overline F)$ is an $(x,x)$-separation.
Conversely, suppose that $(F,S,\overline F)$ is an
$(x,x)$-separation. Suppose for a contradiction that $D-S$ contains a directed cycle $C=xv_1\cdots v_rx$ where $r\ge1$.
Since $V(C)\cap S=\emptyset$ and
$N^+(x)\cap\overline F=\emptyset$, we have $v_1\in F$.
The condition $A_D(F,\overline F)=\emptyset$ then implies
inductively that $v_i\in F$ for every $1\le i\le r$.
But $v_rx\in A(D)$ gives $v_r\in N^-(x)\cap F$,
contrary to the definition of an $(x,x)$-separation.
Thus $S$ is $(x,x)$-separating.

Now let $(F,S,\overline F)$ be an $(x,x)$-separation
with $S$ an $(x,x)$-cut and let
$S'=N^+(F\cup\{x\})$.
The conditions $A_D(F,\overline F)=\emptyset$ and
$N^+(x)\cap\overline F=\emptyset$ imply $S'\subseteq S$.
In particular, $x\notin S'$.
Suppose that $D-S'$ contains a directed cycle
$C=xv_1\cdots v_rx$ where $r\ge1$.
Since $S'=N^+(F\cup\{x\})$ and
$V(C)\cap S'=\emptyset$, it follows inductively that
$v_i\in F$ for every $1\le i\le r$.
But $v_rx\in A(D)$ gives $v_r\in N^-(x)\cap F$,
a contradiction.
Thus $S'$ is $(x,x)$-separating.
Since $S$ is an $(x,x)$-cut and $S'\subseteq S$, we have
$|S|\le |S'|\le |S|$ and hence $S'=S$.
In the reverse digraph, $(\overline F,S,F)$ is an
$(x,x)$-separation and $S$ is still an $(x,x)$-cut.
Applying the same argument gives
$N^-(\overline F\cup\{x\})=S$.
Therefore $N^+(F\cup\{x\})=S=N^-(\overline F\cup\{x\})$.

Finally, since $x\notin S$, each of the two triples in the
statement consists of pairwise disjoint sets whose union
is $V$.
For the first triple, suppose that $uv\in A(D)$ with
$u\in F\setminus\{x\}$ and
$v\in\overline F\cup\{x\}$.
If $v\in\overline F$, then
$uv\in A_D(F,\overline F)$, a contradiction.
Otherwise $v=x$, and hence
$u\in N^-(x)\cap F$, again a contradiction.
Thus $A_D(F\setminus\{x\},\overline F\cup\{x\})=\emptyset$.
For the second triple, suppose that $uv\in A(D)$ with
$u\in F\cup\{x\}$ and
$v\in\overline F\setminus\{x\}$.
If $u\in F$, then $uv\in A_D(F,\overline F)$, a contradiction.
Otherwise $u=x$, and hence $v\in N^+(x)\cap\overline F$, again a contradiction. Thus $A_D(F\cup\{x\},\overline F\setminus\{x\})=\emptyset$.
Since $D$ has no loops, $x\notin N^+(x)\cup N^-(x)$.
Together with the neighborhood conditions,
this gives $N^+(x)\cap(\overline F\cup\{x\})=\emptyset$ and
$N^-(x)\cap(F\setminus\{x\})=\emptyset$ with 
$N^+(x)\cap(\overline F\setminus\{x\})=\emptyset$ and
$N^-(x)\cap(F\cup\{x\})=\emptyset$.
Thus both triples are $(x,x)$-separations.
\qed

We next record vertex-fragment lemma~\cite[Lemma~3.1]{Mader2010JGT} given by Mader. The statement of Lemma~\ref{lem:crossing-separations} is actually a slight general version of Mader's original vertex-fragment lemma~\cite[Lemma~3.1]{Mader2010JGT}.
We state it for directed separations so that it can also be used
for usual fragments.
\begin{lemma}\label{lem:crossing-separations}
	Let $(F,S,\overline F)$ and $(H,T,\overline H)$ be directed
	separations. Let $I=F\cap H$ and $L=\overline F\cap\overline H$ with $J^+=(S\cap H)\cup(S\cap T)\cup(F\cap T)$ and $J^-=(S\cap\overline H)\cup(S\cap T)\cup(\overline F\cap T)$.
	Then the following statements hold.
	\begin{enumerate}
		\item[(i)]
		We have $N^+(I)\subseteq J^+$,
		$N^-(L)\subseteq J^-$
		and $|J^+|+|J^-|=|S|+|T|$.
		
		\item[(ii)]
		If $(H,T,\overline H)$ is a $(y,y)$-separation,
		$T$ is a $(y,y)$-cut and $y\in F$, then
		$(I,J^+,V\setminus(I\cup J^+))$
		is a $(y,y)$-separation. Moreover,
		$|J^+|\ge |T|$ and $|S\cap H|\ge|\overline F\cap T|$.
		Equality holds in either inequality if and only if
		$I$ is a positive $y$-fragment to $J^+$.
	\end{enumerate}
\end{lemma}

\pf
For \textup{(i)}, let $v\in N^+(I)$.
Then $uv\in A(D)$ for some $u\in I$ and $v\notin I$.
Since $u\in F\cap H$, the conditions
$A_D(F,\overline F)=\emptyset$ and
$A_D(H,\overline H)=\emptyset$ imply
$v\notin\overline F\cup\overline H$.
Consequently,
$$
v\in(F\cup S)\cap(H\cup T)
=(F\cap H)\cup(S\cap H)\cup(S\cap T)\cup(F\cap T)
=I\cup J^+.$$
As $v\notin I$, we obtain $v\in J^+$.
Thus $N^+(I)\subseteq J^+$.

Now let $u\in N^-(L)$.
Then $uv\in A(D)$ for some $v\in L$, and $u\notin L$.
Since $v\in\overline F\cap\overline H$, the same separation
conditions imply $u\notin F\cup H$.
Hence
$u\in(\overline F\cup S)\cap(\overline H\cup T)=L\cup J^-$.
As $u\notin L$, we obtain $u\in J^-$.
Thus $N^-(L)\subseteq J^-$.

The three sets in each of the definitions of $J^+$ and
$J^-$ are pairwise disjoint.
The two separations therefore give
$|J^+|=|S\cap H|+|S\cap T|+|F\cap T|$ and $|J^-|=|S\cap\overline H|+|S\cap T|+|\overline F\cap T|$ with $|S|=|S\cap H|+|S\cap T|+|S\cap\overline H|$ and $|T|=|F\cap T|+|S\cap T|+|\overline F\cap T|$.
Adding the first two equalities and comparing with the
last two yields
$|J^+|+|J^-|=|S|+|T|$.
This proves \textup{(i)}.

For \textup{(ii)}, since $y\in F$ and
$(H,T,\overline H)$ is a $(y,y)$-separation, we have
$y\notin S\cup T$.
As $J^+\subseteq S\cup T$, it follows that $y\notin J^+$.
The conditions $y\in F$ and
$A_D(F,\overline F)=\emptyset$ give
$N^+(y)\subseteq F\cup S$.
Also, the $(y,y)$-separation $(H,T,\overline H)$ gives
$N^+(y)\subseteq H\cup T$ and
$N^-(y)\cap H=\emptyset$.
Consequently, we get
$N^+(y)\subseteq(F\cup S)\cap(H\cup T)=I\cup J^+$
and $N^-(y)\cap I=\emptyset$.
The definitions give $I\cap J^+=\emptyset$, and
\textup{(i)} gives
$A_D(I,V\setminus(I\cup J^+))=\emptyset$.
Thus $(I,J^+,V\setminus(I\cup J^+))$ is a
$(y,y)$-separation.
By Lemmas~\ref{lem:vertex-fragments}
and~\ref{lem:root-menger}, we obtain
$|J^+|\ge c_D(y)=|T|$.

The cardinality formulas above also give
$|J^+|-|T|=|S\cap H|-|\overline F\cap T|$.
Hence $|S\cap H|\ge|\overline F\cap T|$, and equality
in either inequality is equivalent to equality in the other.
Since $(I,J^+,V\setminus(I\cup J^+))$ is already a
$(y,y)$-separation, $I$ is a positive $y$-fragment to $J^+$
if and only if $J^+$ is a $(y,y)$-cut.
By Lemma~\ref{lem:root-menger}, this is equivalent to
$|J^+|=c_D(y)=|T|$.
This proves \textup{(ii)}.
\qed

\subsection{Usual fragments and their relation to vertex fragments}

Fix an integer $q\ge1$. For the remainder of this section, we assume that
$\kappa(D)=q$ and $\delta(D)\ge q+1$.
A vertex $x\in V$ is called \emph{good} if
$c_D(x)\ge q+1$ and \emph{bad} otherwise.
Let
$G=\{x\in V:c_D(x)\ge q+1\}$.
By Lemma~\ref{lem:root-menger}, every bad vertex $b$ satisfies
$q\le\kappa(D)\le c_D(b)\le q$, hence $c_D(b)=q$.
A nonempty set $B\subseteq V$ is an
\emph{positive $q$-fragment} if
$|N^+(B)|=q$ and $V\setminus(B\cup N^+(B))\neq\emptyset$. An \emph{negative $q$-fragment} is defined similarly by $|N^-(B)|=q$ and $V(D)\setminus(B\cup N^-(B))\neq\emptyset$.
A positive $q$-fragment $B$ is called a \emph{positive end}
if there is no positive $q$-fragment $B'$ with
$B'\subsetneq B$.
A \emph{negative end} is defined analogously.
Following Hamidoune~\cite{Hamidoune1977}, a usual
fragment $A$ is called an \emph{atom} if
$|A|\le |B|$ for every positive or negative $q$-fragment $B$.
In particular, every atom is an end.
Below, the statement of \emph{fragment}, \emph{end} and
\emph{atom} refer to usual fragments.
We use the term \emph{$x$-fragment} when we refer to
Mader's vertex fragments associated with $x\in V$.
Reversing all arcs of $D$ interchanges positive and
negative fragments and preserves $\delta(D)$,
$\kappa(D)$ and $c_D(x)$ for every $x\in V$.


\begin{lemma}\label{lem:fragment-basics}
	Let $q\ge1$ be an integer, and let $D$ be a finite simple
	digraph with $\kappa(D)=q$ and $\delta(D)\ge q+1$.
	Then the following statements hold.
	\begin{enumerate}
		\item[(i)]
		If $\emptyset\neq X\subseteq V$ and
		$V\setminus(X\cup N^+(X))\neq\emptyset$, then
		$|N^+(X)|\ge q$. If $\emptyset\neq X\subseteq V$ and
		$V\setminus(X\cup N^-(X))\neq\emptyset$, then
		$|N^-(X)|\ge q$.
		
		\item[(ii)]
		We have $|B|\ge2$ for every fragment $B$.
		
		\item[(iii)]
		If $B$ is a positive fragment and $S=N^+(B)$, then
		$C=V\setminus(B\cup S)$ is a negative fragment with
		$N^-(C)=S$. If $B$ is a negative fragment and $S=N^-(B)$, then $C=V\setminus(B\cup S)$ is a positive fragment with
		$N^+(C)=S$.
		
		\item[(iv)]
		Every positive fragment contains a positive end, and every
		negative fragment contains a negative end.
		If $B$ is an end, then $D[B]$ is strongly connected.
	\end{enumerate}
\end{lemma}

\pf
For \textup{(i)}, let $S=N^+(X)$ and
$C=V\setminus(X\cup S)$.
By assumption, both $X$ and $C$ are nonempty.
Choose $u\in X$ and $v\in C$.
Suppose that $P=v_0v_1\cdots v_r$ is an
$(u,v)$-path in $D-S$.
Since $v_0\in X$ and $v_r\notin X$, there is a smallest
index $j$ such that $v_j\notin X$.
Then $j\ge1$, $v_{j-1}\in X$ and
$v_{j-1}v_j\in A(D)$, hence
$v_j\in N^+(X)=S$,
contrary to $V(P)\cap S=\emptyset$.
Thus $D-S$ is not strongly connected, and hence
$|N^+(X)|=|S|\ge\kappa(D)=q$.
Applying the same argument in the reverse digraph proves
the assertion for $N^-(X)$.

For \textup{(ii)}, let $B$ be a positive fragment and
choose $u\in B$.
Since
$N^+(u)\subseteq(B\setminus\{u\})\cup N^+(B)$,
the simplicity of $D$ gives
$q+1\leq d^+(u)=|N^+(u)|\leq |B|-1+|N^+(B)|=|B|-1+q$.
Therefore $|B|\geq2$.
The same argument with in neighborhoods and indegrees
proves the assertion for negative fragments.

For \textup{(iii)}, let $B$, $S$ and $C$ be as in the
statement.
Since $B$ is a positive fragment, we have $|S|=q$ and
$B,C\neq\emptyset$.
Let $u\in N^-(C)$.
Then $uv\in A(D)$ for some $v\in C$ and $u\notin C$.
If $u\in B$, then $v\notin B$ and $uv\in A(D)$ imply
$v\in N^+(B)=S$, contrary to $v\in C$.
Thus $u\notin B\cup C$, and hence $u\in S$.
It follows that $N^-(C)\subseteq S$.
Consequently, we get
$\emptyset\neq B\subseteq V\setminus(C\cup N^-(C))$.
Applying the negative assertion of \textup{(i)} to $C$
gives
$q\le |N^-(C)|\le |S|=q$.
Hence $N^-(C)=S$.
Since $V\setminus(C\cup N^-(C))=B\neq\emptyset$,
the set $C$ is a negative fragment.
Reversing all arcs proves the corresponding assertion
for a negative fragment $B$.

For \textup{(iv)}, let $B$ be a positive fragment.
Since $D$ is finite, we may choose a positive fragment
$E\subseteq B$ of minimum cardinality among all positive
fragments contained in $B$.
If a positive fragment $E'$ satisfied $E'\subsetneq E$,
then $E'\subseteq B$ and $|E'|<|E|$, contrary to the
choice of $E$.
Thus $E$ is a positive end.
Now let $B$ be a positive end and let
$S=N^+(B)$ with $C=V\setminus(B\cup S)$.
Then $|S|=q$ and $C\neq\emptyset$.
Choose a strongly connected component $D[U]$ of $D[B]$
such that $A_D(U,B\setminus U)=\emptyset$.
Then $U\neq\emptyset$ and $N^+(U)\subseteq S$.
Let $v\in N^+(U)$.
Then $uv\in A(D)$ for some $u\in U$ and $v\notin U$.
If $v\in B$, then $uv\in A_D(U,B\setminus U)$, a contradiction.
Hence $v\notin B$, and the conditions $u\in B$ and
$uv\in A(D)$ give $v\in N^+(B)=S$.
Therefore $N^+(U)\subseteq S$.
Since $U\subseteq B$, we also have
$\emptyset\neq C
\subseteq V\setminus(U\cup N^+(U))$.
Statement \textup{(i)} now gives
$q\le |N^+(U)|\le |S|=q$.
Thus $U$ is a positive fragment contained in $B$.
Since $B$ is a positive end, we obtain $U=B$.
Consequently, $D[B]=D[U]$ is strongly connected.
The corresponding assertions for negative fragments
and negative ends follow by applying the same argument in the reverse digraph.
\qed

The next lemma gives the connection between vertex fragments
associated with a bad vertex and usual fragments.

\begin{lemma}\label{lem:root-to-ordinary}
	Let $q\ge1$ be an integer, and let $D$ be a finite simple
	digraph with $\kappa(D)=q$ and $\delta(D)\ge q+1$.
	Let $b\in V$ satisfy $c_D(b)\le q$.
	Then there exist a $(b,b)$-cut $T$ and a positive
	$b$-fragment $H$ to $T$ such that $b\notin H$.
	For any such choice of $T$ and $H$, let
	$K=V\setminus(H\cup T)$.
	Then $|T|=q$ and $b\in K$ and $A_D(H,K)=\emptyset$, $N^+(b)\subseteq H\cup T$ and $N^-(b)\cap H=\emptyset$ hold.
	Moreover, $H$ and $K\setminus\{b\}$ are disjoint nonempty
	usual positive and negative $q$-fragments respectively
	with $N^+(H)=T=N^-(K\setminus\{b\})$.
\end{lemma}

\pf
By Lemma~\ref{lem:root-menger},
$q=\kappa(D)\le c_D(b)\le q$
and hence $c_D(b)=q$.
Choose a $(b,b)$-cut $T$.
Then $|T|=c_D(b)=q$.
By Lemma~\ref{lem:vertex-fragments}, there is a
$(b,b)$-separation $(H_0,T,K_0)$ and
$(H_0\setminus\{b\},T,K_0\cup\{b\})$
is also a $(b,b)$-separation.
Since $T$ is a $(b,b)$-cut and
$H_0\setminus\{b\}$ is a positive $b$-fragment to $T$
that does not contain $b$.
This proves the existence assertion.
Now fix any such $T$ and $H$, and let
$K=V\setminus(H\cup T)$. Since $b\notin H\cup T$, we have $b\in K$.
The defining of the $(b,b)$-separation
$(H,T,K)$ give $A_D(H,K)=\emptyset$, $N^+(b)\cap K=\emptyset$ and $N^-(b)\cap H=\emptyset$.
In particular, $N^+(b)\subseteq H\cup T$.
Together with $|T|=q$, these finish the first part of the proof.

Let $L=K\setminus\{b\}$.
Since $D$ is simple and $\delta(D)\ge q+1$, we have
$|N^+(b)|=d^+(b)\ge q+1>|T|$.
Choose $u\in N^+(b)\setminus T$.
The inclusion $N^+(b)\subseteq H\cup T$ gives $u\in H$,
hence $H\neq\emptyset$.
Similarly, $|N^-(b)|=d^-(b)\ge q+1>|T|$.
Choose $v\in N^-(b)\setminus T$.
Since $N^-(b)\cap H=\emptyset$ and $v\neq b$,
we have $v\in K\setminus\{b\}=L$.
Thus $L\neq\emptyset$.

Let $v\in N^+(H)$.
Then $uv\in A(D)$ for some $u\in H$, and $v\notin H$.
If $v\in K$, then $uv\in A_D(H,K)$, a contradiction.
Hence $v\in T$, and therefore
$N^+(H)\subseteq T$.
Since $b\in K$, we have
$b\notin H\cup N^+(H)$.
Applying Lemma~\ref{lem:fragment-basics}\textup{(i)}
to the nonempty set $H$ gives
$q\le |N^+(H)|\le |T|=q$.
Consequently, $N^+(H)=T$.
The nonempty set $K$ is the complement of
$H\cup N^+(H)$ in $V$, hence $H$ is an  usual positive
$q$-fragment.

Next, let $u\in N^-(L)$.
Then $uv\in A(D)$ for some $v\in L$ and $u\notin L$.
Since $L=K\setminus\{b\}$, we have
$u\in H\cup T\cup\{b\}$.
If $u\in H$, then $uv\in A_D(H,K)$, a contradiction.
If $u=b$, then $v\in N^+(b)\subseteq H\cup T$,
contrary to $v\in L\subseteq K$.
Thus $u\in T$ and therefore
$N^-(L)\subseteq T$.
Since $b\notin L\cup T$, it follows that
$b\notin L\cup N^-(L)$.
Applying the negative assertion of
Lemma~\ref{lem:fragment-basics}\textup{(i)}
to the nonempty set $L$ gives
$q\le |N^-(L)|\le |T|=q$.
Consequently, $N^-(L)=T$.
Since $b\in V\setminus(L\cup N^-(L))$,
the set $L$ is an usual negative $q$-fragment.
Finally, $L\subseteq K$ and $H\cap K=\emptyset$ give
$H\cap L=\emptyset$.
\qed

\subsection{The crossing reduction and atoms}

Let $q\ge1$ be an integer, and let $D$ be a finite simple
digraph with $\kappa(D)=q$ and $\delta(D)\ge q+1$.
\begin{lemma}\label{lem:crossing-reduction}
	Let $B$ be a positive $q$-fragment with $S=N^+(B)$.
	Let $b\in B$ satisfy $c_D(b)\le q$.
	Then at least one of the following statements holds.
	\begin{enumerate}
		\item[(i)]
		There is a positive $q$-fragment
		$I\subseteq B\setminus\{b\}$.
		
		\item[(ii)]
		There is a negative $q$-fragment $L\subseteq B\cup S$
		such that $b\notin L$ and $N^+(b)\cap L=\emptyset$ with
		$|L|\le |B|-2$.
	\end{enumerate}
  If $B$ is a negative $q$-fragment with $S=N^-(B)$, and
  $b\in B$ satisfies $c_D(b)\le q$, then at least one of the
  following statements holds.
    \begin{enumerate}
    	\item[(iii)]
    	There is a negative $q$-fragment
    	$I\subseteq B\setminus\{b\}$.
    	
    	\item[(iv)]
    	There is a positive $q$-fragment $L\subseteq B\cup S$
    	such that $b\notin L$ and $N^-(b)\cap L=\emptyset$ with
    	$|L|\le |B|-2$.
    \end{enumerate}
\end{lemma}

\pf
Let $C=V\setminus(B\cup S)$.
Since $B$ is a positive $q$-fragment, we have
$|S|=q$, $C\neq\emptyset$ and
$A_D(B,C)=\emptyset$.
Thus $(B,S,C)$ is a directed separation.
By Lemma~\ref{lem:root-menger}, we have $c_D(b)=q$.
Choose a $(b,b)$-separation $(H,T,K)$ as in
Lemma~\ref{lem:root-to-ordinary}.
Then $T$ is a $(b,b)$-cut, $|T|=q$ and $b\in K$.
Let $I=B\cap H$ with $J^+=(S\cap H)\cup(S\cap T)\cup(B\cap T)$ and
$J^-=(S\cap K)\cup(S\cap T)\cup(C\cap T)$.
Applying Lemma~\ref{lem:crossing-separations}\textup{(i)}
to $(B,S,C)$ and $(H,T,K)$ gives
$N^+(I)\subseteq J^+$, $N^-(C\cap K)\subseteq J^-$
and $|J^+|+|J^-|=|S|+|T|=2q$.
Since $b\in B$, Lemma~\ref{lem:crossing-separations}\textup{(ii)} 
shows that
$(I,J^+,V\setminus(I\cup J^+))$
is a $(b,b)$-separation. In particular,
$N^+(b)\subseteq I\cup J^+$ and $|J^+|\ge |T|=q$.
Also, $b\in B\cap K$ gives
$b\notin C\cup S\cup H\cup T$. Hence
$b\notin I\cup J^+$ and $b\notin(C\cap K)\cup J^-$.

Suppose first that $|J^+|=q$.
Since $D$ is simple and $\delta(D)\ge q+1$, we have
$|N^+(b)|=d^+(b)\ge q+1>|J^+|$.
Choose $u\in N^+(b)\setminus J^+$.
The inclusion $N^+(b)\subseteq I\cup J^+$ gives
$u\in I$, so $I\neq\emptyset$.
Moreover, $N^+(I)\subseteq J^+$ and
$b\notin I\cup J^+$ imply
$b\notin I\cup N^+(I)$.
Lemma~\ref{lem:fragment-basics}\textup{(i)} therefore gives
$q\le |N^+(I)|\le |J^+|=q$.
Thus $|N^+(I)|=q$, and
$V\setminus(I\cup N^+(I))$ is nonempty since it contains
$b$.
Consequently, $I$ is a positive $q$-fragment.
Since $I=B\cap H$ and $b\notin H$, we have
$I\subseteq B\setminus\{b\}$.
This proves \textup{(i)}.

Now suppose that $|J^+|=q+\ell$ for some integer
$\ell\ge1$.
The equality $|J^+|+|J^-|=2q$ gives
$|J^-|=q-\ell<q$.
If $C\cap K\neq\emptyset$, then
$N^-(C\cap K)\subseteq J^-$ and
$b\notin(C\cap K)\cup J^-$ imply
$b\notin(C\cap K)\cup N^-(C\cap K)$.
Applying the negative assertion of
Lemma~\ref{lem:fragment-basics}\textup{(i)} to $C\cap K$
gives
$q\le |N^-(C\cap K)|\le |J^-|=q-\ell<q$,
a contradiction.
Hence $C\cap K=\emptyset$.

Let $L=K\setminus\{b\}$.
By Lemma~\ref{lem:root-to-ordinary}, $L$ is a negative
$q$-fragment.
Since $C\cap K=\emptyset$ and
$V=B\cup S\cup C$, we have $K\subseteq B\cup S$,
and hence $L\subseteq B\cup S$.
Also, $b\notin L$ by definition.
By Lemma~\ref{lem:root-to-ordinary},
$N^+(b)\subseteq H\cup T$.
As $L\subseteq K$ and $(H,T,K)$ is a directed separation,
we obtain
$N^+(b)\cap L=\emptyset$.
It remains to estimate $|L|$.
The disjoint decompositions defining $J^+$ and $S$ give
$$\ell=|J^+|-|S|=|S\cap H|+|S\cap T|+|B\cap T|-\bigl(|S\cap H|+|S\cap T|+|S\cap K|\bigr)=|B\cap T|-|S\cap K|.$$
Since $C\cap K=\emptyset$, the set $K$ is the disjoint
union of $B\cap K$ and $S\cap K$.
Also, $(H,T,K)$ partitions $V$, hence
$|B\cap K|=|B|-|B\cap H|-|B\cap T|$.
Using $b\in K$ and $I=B\cap H$, we obtain
$$
\begin{aligned}
	|L|=|K|-1=|B\cap K|+|S\cap K|-1
	&=|B|-|B\cap H|-|B\cap T|+|S\cap K|-1\\
	&=|B|-|I|-\ell-1\le |B|-2,
\end{aligned}
$$
where the last inequality follows from $|I|\ge0$ and
$\ell\ge1$.
This proves \textup{(ii)}.
Applying the same argument to the reverse digraph proves
the assertion for negative $q$-fragments.
\qed

\begin{corollary}\label{cor:good-atoms}
	Let $q\ge1$ be an integer, and let $D$ be a finite simple
	digraph with $\kappa(D)=q$ and $\delta(D)\ge q+1$.
	If $A$ is an atom of $D$, then $c_D(x)\ge q+1$
	for every $x\in A$.
\end{corollary}

\pf
Suppose, for a contradiction, that $c_D(b)\le q$
for some $b\in A$.
Assume first that $A$ is a positive atom.
Apply Lemma~\ref{lem:crossing-reduction} to $A$ and $b$.

If \textup{(i)} holds, then there is a positive
$q$-fragment $I\subseteq A\setminus\{b\}$.
Since $A$ is an atom, we obtain
$|A|\le |I|\le |A|-1$,
a contradiction.

If \textup{(ii)} holds, then there is a negative
$q$-fragment $L$ with $|L|\le |A|-2$.
The definition of an atom gives
$|A|\le |L|\le |A|-2$,
again a contradiction.

For a negative atom $A$, the negative version of
Lemma~\ref{lem:crossing-reduction} gives either a negative
$q$-fragment $I\subseteq A\setminus\{b\}$ or a positive
$q$-fragment $L$ with $|L|\le |A|-2$.
The same inequalities contradict the definition of an atom.
Therefore $c_D(x)\ge q+1$ for every $x\in A$.
\qed

We shall also use the following atom property given by Hamidoune~\cite{Hamidoune1977}. For completeness in this paper,
we include its proof.

\begin{proposition}\label{prop:atom-containment}
	Let $q\ge1$ be an integer, and let $D$ be a finite simple
	digraph with $\kappa(D)=q$ and $\delta(D)\ge q+1$.
	Let $A$ be an atom and $B$ a $q$-fragment,
	both positive or both negative.
	If $A\cap B\neq\emptyset$, then $A\subseteq B$.
\end{proposition}

\pf
We may assume that both $A$ and $B$ are positive.
Let $I=A\cap B$ and suppose for a contradiction that
$\emptyset\neq I\subsetneq A$.
Let $S=N^+(A)$ with $C=V\setminus(A\cup S)$ and $T=N^+(B)$ with  $K=V\setminus(B\cup T)$.
Since $A$ and $B$ are positive $q$-fragments, we have
$|S|=|T|=q$ and $C,K\neq\emptyset$.
Moreover, $(A,S,C)$ and $(B,T,K)$ are directed separations.
By Lemma~\ref{lem:fragment-basics}\textup{(iii)},
$K$ is a negative $q$-fragment.
Let $J^+=(S\cap B)\cup(S\cap T)\cup(A\cap T)$ and $J^-=(S\cap K)\cup(S\cap T)\cup(C\cap T)$.
Applying Lemma~\ref{lem:crossing-separations}\textup{(i)}
to $(A,S,C)$ and $(B,T,K)$ gives
$N^+(I)\subseteq J^+$, $N^-(C\cap K)\subseteq J^-$
and $|J^+|+|J^-|=|S|+|T|=2q$.
Since $I\cup J^+\subseteq B\cup T$ and
$N^+(I)\subseteq J^+$, we have
$\emptyset\neq K\subseteq V\setminus(I\cup N^+(I))$.
If $|J^+|\le q$, then
Lemma~\ref{lem:fragment-basics}\textup{(i)} gives
$q\le |N^+(I)|\leq |J^+|\le q$.
Thus $|N^+(I)|=q$, and $I$ is a positive $q$-fragment.
Since $A$ is an atom and $I\subsetneq A$, this gives
$|A|\le |I|<|A|$, a contradiction.
Consequently,
$|J^+|>q$ and $|J^-|=2q-|J^+|<q$.

We next show that $C\cap K=\emptyset$.
Since $I\subseteq A$ and $A\cap C=\emptyset$,
we have $I\cap(C\cap K)=\emptyset$.
Also, $J^-\subseteq S\cup T$ and
$I\cap(S\cup T)=\emptyset$, hence $I\cap J^-=\emptyset$.
Together with $N^-(C\cap K)\subseteq J^-$, these give
$\emptyset\neq I\subseteq V\setminus\bigl((C\cap K)\cup N^-(C\cap K)\bigr)$.
If $C\cap K\neq\emptyset$, then the negative assertion of
Lemma~\ref{lem:fragment-basics}\textup{(i)} yields
$q\leq |N^-(C\cap K)|\le |J^-|<q$,
a contradiction. Thus $C\cap K=\emptyset$.
The disjoint decompositions of $J^+$ and $S$ give
$|J^+|=|S\cap B|+|S\cap T|+|A\cap T|$ and
$|S|=|S\cap B|+|S\cap T|+|S\cap K|$.
Since $|J^+|>q=|S|$, it follows that
$0<|J^+|-|S|=|A\cap T|-|S\cap K|$.
Thus $|S\cap K|<|A\cap T|$.
Since $C\cap K=\emptyset$ and $(A,S,C)$ partitions $V$,
the set $K$ is the disjoint union of $A\cap K$ and
$S\cap K$.
Moreover, $(B,T,K)$ partitions $V$, hence
$|A|=|A\cap B|+|A\cap T|+|A\cap K|$.
Therefore
$$|K|=|A\cap K|+|S\cap K|<|A\cap K|+|A\cap T|=|A|-|A\cap B|<|A|,$$
where the last inequality follows from
$A\cap B\neq\emptyset$.
But $K$ is a negative $q$-fragment and $A$ is an atom,
hence $|A|\le |K|$, a contradiction.
Therefore $A\subseteq B$. The negative case follows by applying the same argument to the reverse digraph.
\qed

\section{Proof of Theorem~\ref{thm:four-vertices}}\label{sec:proof}

\pf
Let $q=k-1$ and let
$G=\{x\in V(D):c_D(x)\ge k\}$.
As in Section~\ref{sec:preliminaries}, the vertices of $G$
are called good, and the remaining vertices are called bad.
Suppose for a contradiction that $|G|\leq3$.
Since $D$ is simple and $\delta(D)\ge k$, we have
$|V(D)|\ge\delta(D)+1\ge k+1\ge4$.
Thus $V(D)\setminus G\neq\emptyset$.
For every $b\in V(D)\setminus G$,
Lemma~\ref{lem:root-menger} gives
$q\le\kappa(D)\le c_D(b)\le q$.
Consequently, $\kappa(D)=q$, $\delta(D)\ge q+1$
and $c_D(b)=q$ for every bad vertex $b$.
All fragments considered below are usual $q$-fragments.

By Lemma~\ref{lem:root-to-ordinary}, there exist a positive
fragment $B_1$ and a negative fragment $B_2$ such that
$B_1\cap B_2=\emptyset$.
If both $|B_1\cap G|\ge2$ and $|B_2\cap G|\ge2$, then
$|G|\ge |B_1\cap G|+|B_2\cap G|\ge4$,
a contradiction.
Hence at least one of these fragments contains at most
one good vertex.

Choose a fragment $F$ of minimum cardinality among all
positive and negative fragments $B$ satisfying
$|B\cap G|\le1$, and let $m=|F|$, that is, the fragment $F$ with $|F\cap G|\le1$ such that
$m=|F|
=\min\bigl\{|B|:B\text{ is a fragment and }|B\cap G|\le1\bigr\}$.
By considering the reverse digaph of $D$ if necessary, we may assume that
$F$ is positive.
Let $S=N^+(F)$.
If a positive fragment $F'\subsetneq F$ existed, then
$|F'\cap G|\le |F\cap G|\leq1$ and $|F'|<m$,
contrary to the choice of $F$.
Thus $F$ is a positive end.
By Lemma~\ref{lem:fragment-basics}\textup{(ii),(iv)},
we have $m\ge2$, and $D[F]$ is strongly connected.
Let $X=F\setminus G$.
Then $|X|=m-|F\cap G|\ge m-1\geq1$. By the minimality of $|F|$, every fragment $B$ with $|B|<m$ satisfies $|B\cap G|\ge2$.
For each $b\in X$, we have $c_D(b)=q$.
Apply Lemma~\ref{lem:crossing-reduction} to $F$ and $b$.
If \textup{(i)} held, then there would be a positive
fragment $I$ with $I\subseteq F\setminus\{b\}\subsetneq F$,
contrary to the fact that $F$ is a positive end.
Thus \textup{(ii)} holds, and we fix a negative fragment
$L_b$ satisfying $b\notin L_b$ and $L_b\subseteq F\cup S$ with
$|L_b|\le m-2$. Moreover, $N^+(b)\cap L_b=\emptyset$ and $|L_b\cap G|\geq2$. Since $|L_b|\le m-2<m$, the choice of $F$ gives
$|L_b\cap G|\ge2$.

	\begin{claim}\label{claim1}
		There is no negative atom in $D$.
	\end{claim}
	
	\pf
	Suppose for a contradiction that $A^-$ is a negative atom.
	By Corollary~\ref{cor:good-atoms} and
	Lemma~\ref{lem:fragment-basics}\textup{(ii)}, we have
	$A^-\subseteq G$ and $|A^-|\ge2$.
	For every $b\in X$, we have $|L_b\cap G|\ge2$.
	Since $A^-$ and $L_b\cap G$ are subsets of $G$, we have
	$|A^-\cap L_b|=|A^-\cap(L_b\cap G)|\geq |A^-|+|L_b\cap G|-|G|
	\geq 2+2-3=1$.
	Thus $A^-\cap L_b\neq\emptyset$.
	Applying Proposition~\ref{prop:atom-containment} to the
	negative atom $A^-$ and the negative fragment $L_b$,
	we obtain $A^-\subseteq L_b$.
	Together with $N^+(b)\cap L_b=\emptyset$, this gives
	$N^+(b)\cap A^-=\emptyset$ for every $b\in X$.
	Consequently, $A_D(X,A^-)=\emptyset$.
	
	Suppose first that $A^-\cap F\neq\emptyset$.
	Since $A^-\subseteq G$ and $|F\cap G|\le1$, there is a
	vertex $g$ such that
	$A^-\cap F=F\cap G=\{g\}$.
	In particular, $F\setminus\{g\}=X$.
	Since $|F|\ge2$, choose $u\in F\setminus\{g\}$.
	The strong connectivity of $D[F]$ gives an
	$(u,g)$-path $P$ in $D[F]$.
	Let $v$ be the precessor of $g$ on $P$.
	Then $v\in F\setminus\{g\}=X$ and $vg\in A(D)$.
	As $g\in A^-$, we obtain
	$vg\in A_D(X,A^-)$, a contradiction.
	Therefore $A^-\cap F=\emptyset$.
	
	Choose $b_0\in X$, which is possible since $X\neq\emptyset$.
	We have $A^-\subseteq L_{b_0}\subseteq F\cup S$.
	Together with $A^-\cap F=\emptyset$, this implies
	$A^-\subseteq S$.
	Let $v\in N^+(X)$.
	Then $uv\in A(D)$ for some $u\in X$, and $v\notin X$.
	If $v\in F$, then
	$v\in F\setminus X=F\cap G$.
	If $v\notin F$, then $u\in X\subseteq F$ and
	$uv\in A(D)$ give $v\in N^+(F)=S$.
	Moreover, $v\notin A^-$, since otherwise
	$uv\in A_D(X,A^-)$.
	Thus $v\in S\setminus A^-$ in this case.
	Consequently,
	$N^+(X)\subseteq(S\setminus A^-)\cup(F\cap G)$.
	
	Since $S\cap F=\emptyset$, the two sets on the right
	are disjoint.
	Using $A^-\subseteq S$, $|S|=q$, $|A^-|\ge2$ and
	$|F\cap G|\le1$, we obtain
	$|N^+(X)|\leq |S\setminus A^-|+|F\cap G|=q-|A^-|+|F\cap G|\le q-2+1=q-1$.

	On the other hand, $A^-\subseteq G$ and $X=F\setminus G$
	give $A^-\cap X=\emptyset$.
	Moreover, $A_D(X,A^-)=\emptyset$ implies
	$A^-\cap N^+(X)=\emptyset$.
	Hence
	$\emptyset\neq A^-\subseteq V(D)\setminus(X\cup N^+(X))$.
	Since $X\neq\emptyset$,
	Lemma~\ref{lem:fragment-basics}\textup{(i)} gives
	$q\le |N^+(X)|\le q-1$, a contradiction.
	\qed
	
	Since $D$ is finite and has at least one fragment, the family
	of all positive and negative $q$-fragments is nonempty and
	finite. Hence an atom exists. Fix an atom $A$, which is positive by Claim~\ref{claim1}.
	By Corollary~\ref{cor:good-atoms} and
	Lemma~\ref{lem:fragment-basics}\textup{(ii)},
	we have $A\subseteq G$ and $2\le |A|\le |G|\le3$.

	\begin{claim}\label{claim2}
		There exists a negative end $E$ such that
		$|E\cap G|=2$ and $E\setminus G\neq\emptyset$.
		Moreover, $|E|<m$ and $|G|=3$.
	\end{claim}
	
	\pf
	We first show that there exist a bad vertex $b\in F$
	and a good vertex $g\in G$ such that $bg\in A(D)$.
	
	Suppose first that $F\cap G=\{g\}$.
	Since $D[F]$ is strongly connected and $|F|\ge2$,
	the vertex $g$ has an in-neighbor $b\in F\setminus\{g\}$.
	As $F\cap G=\{g\}$, the vertex $b$ is bad.
	Thus $bg\in A(D)$.
	
	Now suppose that $F\cap G=\emptyset$ and choose $b'\in F$.
	Since $L_{b'}\subseteq F\cup S$, we have
	$L_{b'}\cap G\subseteq S\cap G$, and hence
	$|S\cap G|\ge |L_{b'}\cap G|\ge2$.
	Choose $g\in S\cap G$.
	Since $S=N^+(F)$, there exists $b\in F$ such that
	$bg\in A(D)$.
	Every vertex of $F$ is bad, hence $b$ is bad.
	
	In either case, there exist $b\in F\setminus G$ and $g\in G$
	such that $bg\in A(D)$.
	Since $N^+(b)\cap L_b=\emptyset$, we have $g\notin L_b$.
	Consequently, $2\leq |L_b\cap G|\leq |G|-1\leq2$.
	Thus $|G|=3$ and $|L_b\cap G|=2$.
	By Lemma~\ref{lem:fragment-basics}\textup{(iv)},
	$L_b$ contains a negative end $E$.
	Since $|E|\leq |L_b|\leq m-2<m$,
	the choice of $F$ gives
	gives $|E\cap G|\ge2$.
	On the other hand, $E\subseteq L_b$ gives
	$|E\cap G|\leq |L_b\cap G|=2$.
	Therefore $|E\cap G|=2$.
	
	It remains to show that $E$ contains a bad vertex.
	Suppose otherwise that $E\setminus G=\emptyset$.
	Then $E\subseteq G$ and since $|E\cap G|=2$,
	we have $|E|=2$.
	By Lemma~\ref{lem:fragment-basics}\textup{(ii)},
	every positive and negative $q$-fragment has at least
	two vertices.
	Thus $E$ has minimum cardinality among all fragments
	of both signs, and hence is a negative atom.
	This contradicts Claim~\ref{claim1}.
	Consequently, $E\setminus G\neq\emptyset$.
	Finally, $|E|<m$ follows from
	$|E|\le |L_b|\le m-2$. This proves the claim.
	\qed

	Fix a negative end $E$ as in Claim~\ref{claim2}.
	By Lemma~\ref{lem:fragment-basics}\textup{(iv)},
	$D[E]$ is strongly connected.
	
	\begin{claim}\label{claim3}
		$A_D(A,E\setminus G)=\emptyset$.
	\end{claim}
	
	\pf
	Let $y\in E\setminus G$ be arbitrary.
	Since $y$ is bad, we have $c_D(y)=q$.
	Apply the negative version of
	Lemma~\ref{lem:crossing-reduction} to $E$ and $y$.
	If \textup{(iii)} held, then there would be a negative
	$q$-fragment $I_y$ such that
	$I_y\subseteq E\setminus\{y\}\subsetneq E$,
	contrary to the fact that $E$ is a negative end.
	Thus \textup{(iv)} holds, and there is a positive
	$q$-fragment $M_y$ satisfying
	$|M_y|\le |E|-2$ and
	$N^-(y)\cap M_y=\emptyset$.
	Since $|E|<m$, we have $|M_y|<m$. The choice of $F$ therefore gives $|M_y\cap G|\ge2$.
	By Claim~\ref{claim2}, we have
	$A\subseteq G$, $|A|\ge2$ and $|G|=3$.
	Consequently,
	$|A\cap M_y|=|A\cap(M_y\cap G)|\geq |A|+|M_y\cap G|-|G|\geq 2+2-3=1$.
	Thus $A\cap M_y\neq\emptyset$.
	Applying Proposition~\ref{prop:atom-containment} to the
	positive atom $A$ and the positive $q$-fragment $M_y$,
	we obtain $A\subseteq M_y$.
	If $xy\in A(D)$ for some $x\in A$, then
	$x\in N^-(y)\cap M_y$, contrary to the choice of $M_y$.
	Since $y\in E\setminus G$ was arbitrary, this proves
	Claim~\ref{claim3}.
	\qed
	
	We now complete the proof. We first show that $E\cap G\nsubseteq A$.
	Suppose to the contrary that $E\cap G\subseteq A$.
	By Claim~\ref{claim2}, both $E\cap G$ and $E\setminus G$ are nonempty.
	Choose $a\in E\cap G$ and $b\in E\setminus G$.
	Since $D[E]$ is strongly connected, it contains a directed
	$(a,b)$-path $P=p_0p_1\cdots p_t$.
	Let $j$ be the least index such that $p_j\in E\setminus G$.
	Then $j\ge1$ and $p_{j-1}\in E\cap G\subseteq A$.
	Consequently, $p_{j-1}p_j\in A_D(A,E\setminus G)$,
	contrary to Claim~\ref{claim3}.
	Thus $E\cap G\nsubseteq A$.
	
	Since we have $A\subseteq G$ and
	$2\le |A|\le3$.
	If $|A|=3$, then $A=G$, contradicting $E\cap G\nsubseteq A$.
	Hence $|A|=2$.
	Since $|E\cap G|=2$ and $|G|=3$, the distinct sets
	$A$ and $E\cap G$ intersect in exactly one vertex.
	We may therefore label the vertices of $G$ such that
	$G=\{u,v,w\}$, $A=\{u,v\}$ and $E\cap G=\{u,w\}$.
	In particular, $v\notin E$.
	Since $A$ is a positive atom, it is also a positive end. Hence $D[A]$ is strongly connected by
	Lemma~\ref{lem:fragment-basics}\textup{(iv)}.
	Since $A=\{u,v\}$, a $(v,u)$-path in $D[A]$ consists
	of the single arc $vu$.
	Thus we have $vu\in A(D)$.
	
	Let $Q=N^-(E)$ and $R=E\setminus\{u,w\}=E\setminus G$.
	Since $E$ is a negative fragment, $|Q|=q$ and
	$Q\cap E=\emptyset$.
	Moreover, $v\notin E$, $u\in E$ and $vu\in A(D)$ imply
	$v\in Q$.
	By Claim~\ref{claim2}, we have $R\neq\emptyset$ and
	Claim~\ref{claim3} gives
	$A_D(\{u,v\},R)=\emptyset$.
	
	Let $z\in N^-(R)$.
	By the definition of the in-neighborhood of $R$,
	$z\notin R$ and there exists $r\in R$ such that
	$zr\in A(D)$.
	If $z\in E$, then $z\in E\setminus R=\{u,w\}$.
	The equality $A_D(\{u,v\},R)=\emptyset$ implies $z\neq u$
	and hence $z=w$.
	If $z\notin E$, then $r\in R\subseteq E$ implies
	$z\in N^-(E)=Q$.
	The same equality gives $z\neq v$, hence
	$z\in Q\setminus\{v\}$.
	Therefore let $Y=(Q\setminus\{v\})\cup\{w\}$,
	we obtain
	$N^-(R)\subseteq Y$.
	Since $v\in Q$, $w\in E$ and $Q\cap E=\emptyset$,
	$|Y|=|Q|-1+1=q$ and $Y\cap E=\{w\}$.
	As $u\in E\setminus R$ and $u\neq w$, it follows that
	$u\notin R\cup Y$.
	In particular,
	$u\in V(D)\setminus\bigl(R\cup N^-(R)\bigr)$.
	Thus $R\neq\emptyset$ and
	$V(D)\setminus(R\cup N^-(R))\neq\emptyset$.
	Applying the negative form of
	Lemma~\ref{lem:fragment-basics}\textup{(i)}, we obtain
	$q\le |N^-(R)|\le |Y|=q$.
	Hence $N^-(R)=Y$ and $R$ is a negative fragment.
	However,
	$\emptyset\neq R=E\setminus\{u,w\}\subsetneq E$,
	contrary to the assumption that $E$ is a negative end.
	This contradiction proves $|G|\ge4$, as required.
\qed

\section{Proof of Proposition~\ref{prop:two-vertices-example}}\label{sec:two-vertices-example}
\pf
	Let $k\ge5$. Choose four pairwise disjoint sets $A_1,B_1,A_2,B_2$, each of cardinality $k-1$, and distinct vertices $v_1,v_2$ outside their union.
	For $i=1,2$, choose $X_i\subseteq A_i$ with $|X_i|=k-4$,
	a vertex $a_i\in X_i$ and distinct vertices $b_i,d_i\in B_i$.
	Let
	$V_i=A_i\cup\{v_i\}\cup B_i$, $L_i=A_i\setminus\{a_i\}$ and
	$R_i=B_i\setminus\{b_i\}$.
	For $i=1,2$ and $j=3-i$, let 
	$$
	\begin{aligned}
		E_i={}&(A_i\times B_i)
		\cup\bigl((A_i\cup\{b_i\})\times\{v_i\}\bigr)
		\cup\bigl(\{v_i\}\times(B_i\cup\{a_i\})\bigr)\\
		&{}\cup(R_i\times L_i)
		\cup\bigl((R_i\setminus\{d_i\})\times\{d_i\}\bigr)
		\cup(B_i\times X_j)
		\cup(\{b_i,d_i\}\times A_j).
	\end{aligned}
	$$
	Define $D$ by
	$V(D)=V_1\cup V_2$ and $A(D)=E_1\cup E_2$.
	Then $D$ is a finite simple digraph of order $4k-2$.
	By construction, every vertex has indegree at least $k$ and
	for $i=1,2$,
	$$
	d_D^+(x)=
	\begin{cases}
		k, & x\in A_i\cup\{v_i,b_i\},\\
		2k-3, & x=d_i,\\
		2k-5, & x\in R_i\setminus\{d_i\}.
	\end{cases}
	$$
	Since $k\ge5$ and $d_D^+(v_i)=d_D^-(v_i)=k$, we obtain
	$\delta(D)=k$.
	
	We next prove that $\kappa(D)=k-2$.
	For $\{i,j\}=\{1,2\}$, let
	$S_{ij}=\{b_i,d_i\}\cup X_j$.
	Then $|S_{ij}|=k-2$ and $D-S_{ij}$ has no arc from
	$V_i\setminus S_{ij}$ to $V_j\setminus S_{ij}$.
	Both sets are nonempty, hence $\kappa(D)\le k-2$.
	Conversely, let $Z\subseteq V(D)$ with $|Z|\le k-3$.
	Since $|L_i|=|R_i|=k-2$, both $L_i\setminus Z$ and
	$R_i\setminus Z$ are nonempty. Then both $A_D(L_i,R_i)$ and $A_D(R_i,L_i)$ are nonempty.
	Consequently, $D[H_i]$ is strongly connected, where
	$H_i=(L_i\cup R_i)\setminus Z$.
	Moreover, every vertex of $H_i$ can reach every vertex of
	$B_i\setminus Z$, and every vertex of $A_i\setminus Z$
	can reach every vertex of $H_i$.
	
	Fix $\{i,j\}=\{1,2\}$.
	If $X_j\setminus Z\ne\emptyset$, then an arc from
	$B_i\setminus Z$ to $X_j\setminus Z$ remains.
	If $X_j\subseteq Z$, then
	$|Z\setminus X_j|\le(k-3)-(k-4)=1$.
	Hence at least one of $b_i,d_i$ lies outside $Z$ and an arc from $\{b_i,d_i\}\setminus Z$ to $A_j\setminus Z$ exists.
	In either case, there is a directed path from $H_i$ to $H_j$
	in $D-Z$.
	Applying this in both directions shows that $H_1\cup H_2$
	is contained in a single strongly connected component $C$ of $D-Z$.
	
	If $a_i\notin Z$, then $a_i$ has an in-neighbor in
	$R_j\setminus Z$ and an out-neighbor in $R_i\setminus Z$,
	since $a_i\in X_i$.
	If $b_i\notin Z$, then $b_i$ has an in-neighbor in
	$L_i\setminus Z$ and an out-neighbor in $L_j\setminus Z$.
	If $v_i\notin Z$, then $v_i$ has an in-neighbor in
	$L_i\setminus Z$ and an out-neighbor in $R_i\setminus Z$.
	Thus every surviving vertex belongs to $C$.
	It follows that $D-Z$ is strongly connected, and hence
	$\kappa(D)=k-2$.
	
	For $i=1,2$, choose a bijection $f_i:R_i\to L_i$.
	The directed cycles
	$v_i a_i v_i$, $v_i b_i v_i$ and $v_i r f_i(r)v_i$ $(r\in R_i)$
	are pairwise disjoint outside $v_i$.
	There are $|R_i|+2=k$ such cycles.
	Since $d_D^+(v_i)=k$, we have
	$c_D(v_1)=c_D(v_2)=k$.
	It remains to prove that $c_D(x)\le k-1$ for every
	$x\in V(D)\setminus\{v_1,v_2\}$.
	We exhibit an $(x,x)$-separating set of cardinality $k-1$
	for each such vertex.
	
	Let $x\in L_i$. In $D-B_i$, the only out-neighbor of $x$ is $v_i$ and $N^+_{D-B_i}(\{a_i,v_i\})=\emptyset$.
	Since $x\notin\{a_i,v_i\}$, no directed cycle of $D-B_i$
	passes through $x$. Thus $B_i$ is $(x,x)$-separating.
	
	For $x\in R_i$, consider $D-A_i$.
	We have
	$N^-_{D-A_i}(B_i\cup\{v_i\})=\emptyset$.
	Hence every directed cycle of $D-A_i$ meeting
	$B_i\cup\{v_i\}$ is contained in this set.
	The only directed cycle in $D[B_i\cup\{v_i\}]$ is
	$v_i b_i v_i$, which avoids $R_i$.
	Therefore $A_i$ is $(x,x)$-separating.
	
	Finally, fix $\{i,j\}=\{1,2\}$.
	Since $D-S_{ij}$ has no arc from $V_i\setminus S_{ij}$
	to $V_j\setminus S_{ij}$, no directed cycle of $D-S_{ij}$
	meets both $V_i$ and $V_j$.
	Moreover,
	$N^-_{D[V_i]}(a_i)=\{v_i\}$ and
	$N^+_{D[V_j]}(b_j)=\{v_j\}$.
	It follows that $S_{ij}\cup\{v_i\}$ is $(a_i,a_i)$-separating
	and $S_{ij}\cup\{v_j\}$ is $(b_j,b_j)$-separating.
	
	All these separating sets have cardinality $k-1$ and avoid
	their respective roots.
	Lemma~\ref{lem:root-menger} therefore gives
	$c_D(x)\le k-1$ for every $x\notin\{v_1,v_2\}$.
	Together with $c_D(v_1)=c_D(v_2)=k$, this proves
	$\{x\in V(D):c_D(x)\ge k\}=\{v_1,v_2\}$.
\qed

Thus, for every $k\ge5$, the conclusion of
Theorem~\ref{thm:four-vertices} does not extend to the weaker
connectivity condition $\kappa(D)\ge k-2$.
In fact, under this weaker condition, even three vertices
$x$ with $c_D(x)\ge k$ cannot be guaranteed.

	{\section*{AI Declarations}
	The first three sections of this paper were completed in February 2026. We kept trying to prove the conjecture when $\kappa(D) = k-2$, until GPT~6.3~Astra gave a counterexample in Section~\ref{sec:two-vertices-example}. All mathematical arguments and proofs in the first three sections were constructed by the authors, and the authors also verified the proof in Section~\ref{sec:two-vertices-example}, who take full responsibility for all results.	
	
}

\end{document}